\documentclass[11pt]{article}

\usepackage[T1]{fontenc}
\usepackage[a4paper,margin=1in]{geometry}
\usepackage{amsmath,amssymb,amsthm,mathtools}
\usepackage{newtxtext,newtxmath}
\usepackage{needspace}
\usepackage{enumitem}
\usepackage{indentfirst}
\usepackage[colorlinks=true,linkcolor=blue,citecolor=blue,urlcolor=black]{hyperref}
\usepackage[nameinlink,noabbrev]{cleveref}
\numberwithin{equation}{section}
\newtheorem{theorem}{Theorem}[section]
\newtheorem{proposition}[theorem]{Proposition}
\newtheorem{lemma}[theorem]{Lemma}
\newtheorem{corollary}[theorem]{Corollary}
\theoremstyle{definition}

\theoremstyle{remark}

\crefname{theorem}{Theorem}{Theorems}
\crefname{lemma}{Lemma}{Lemmas}
\crefname{proposition}{Proposition}{Propositions}
\crefname{corollary}{Corollary}{Corollaries}
\crefname{equation}{Equation}{Equations}
\crefname{section}{Section}{Sections}
\crefname{subsection}{Subsection}{Subsections}
\crefname{example}{Example}{Examples}
\crefname{remark}{Remark}{Remarks}
\newcommand{\F}{\mathbb F}

\newcommand{\Aut}{\operatorname{Aut}}

\hypersetup{
 pdftitle={Linking Graphs and Tensor-Prime Factorization of Matroids},pdfauthor={Zihao Huang, Weikang Liang, Miao Wang and Suijie Wang},
 pdfkeywords={tensor products of matroids, linking graphs, unique factorization,
 matroid representations, Cartesian products of graphs}}

\renewenvironment{abstract}
  {\begin{list}{}{\setlength{\leftmargin}{\parindent}\setlength{\rightmargin}{\parindent}}%
   \item\relax\small\noindent\textsc{Abstract.}\ }
  {\end{list}}
\renewcommand{\footnoterule}{\kern-3pt\hrule width 1in\kern2.6pt}

\begin{document}
\begin{center}
  {\Large\bfseries
    Linking Graphs and Unique Tensor Factorization of Matroids\par}
  \vspace{6pt}
  {\large Zihao Huang$^{1}$, Weikang Liang$^{2}$,
    Miao Wang$^{\ast 3}$ and Suijie Wang$^{4}$}\par
\end{center}

\begingroup
\renewcommand{\thefootnote}{}
\makeatletter
\let\@footnotetext\H@@footnotetext
\long\def\@makefntext#1{\parindent=1.8em\noindent\hspace*{\parindent}#1}
\makeatother
\footnotetext{%
\textit{2020 Mathematics Subject Classification.} Primary 05B35; Secondary 05C76, 15A69.\par
\textit{Key words and phrases.} Tensor products of matroids, linking graphs, unique factorization, matroid representations, Cartesian products of graphs.\par
$^{\ast}$\,Corresponding author.}
\endgroup

\vspace{-6pt}

\begin{abstract}
We establish a connection between tensor products of matroids and Cartesian
products of graphs through a new invariant of nonempty simple matroids,
called the linking graph. The linking graph of an abstract tensor product of
connected simple matroids depends only on the factors and is given by the
Cartesian product of their linking graphs. Using this invariant, we prove
that every connected simple matroid of rank at least two admits a unique
tensor-prime factorization up to isomorphism and reordering. We further show
that every representation of a connected simple matroid over a field
$\mathbb F$ is projectively equivalent to a Kronecker product of
$\mathbb F$-representations of the factors in any given tensor factorization.
\end{abstract}

\section{Introduction}
For a matroid $M$, write $E(M)$ for its ground set and $r_M$ for its
rank function, with $r(M)=r_M(E(M))$. Let $U_{r,n}$
denote the uniform matroid of rank $r$ on $n$ elements.
All matroids considered here are finite, connected matroids are
assumed to be nonempty, and representation matrices are taken to
have full row rank.

The tensor product of matroids was studied by
Lov\'asz~\cite{LovaszFlats}, Mason~\cite{MasonGlueing},
and Las Vergnas~\cite{LasVergnas}. We use the following
definition in terms of rank functions~\cite{BercziEtAlFull}.
A matroid $P$ is an \emph{abstract tensor product} of matroids $M_1,\ldots,M_d$
if there is an identification $E(P)=\prod_{i=1}^d E(M_i)$ such that
\begin{equation}\label{eq:tensor-factorization}
 r_P(X_1\times\cdots\times X_d)=\prod_{i=1}^d r_{M_i}(X_i)
 \quad\text{for all }X_i\subseteq E(M_i),\ 1\le i\le d.
\end{equation}
Such an identification is a \emph{tensor factorization} of $P$ into
$M_1,\ldots,M_d$. Unless otherwise stated, we consider tensor
factorizations up to permutation of the coordinates. We omit the
tensor unit $U_{1,1}$ and call a factor
nontrivial if it has more than one element. A matroid of positive rank
with more than one element is \emph{tensor-prime} if it has no tensor
factorization into two nontrivial factors. A tensor factorization is
tensor-prime if each factor is tensor-prime.

The tensor product of two matroids need not exist. For example, Las
Vergnas~\cite{LasVergnas} showed that the V\'amos matroid and $U_{2,3}$
admit no tensor product. Even when a tensor product exists, it need
not be unique. Indeed, two copies of $U_{7,9}$ admit both a
representable tensor product and one that is not representable over
any field~\cite{TyomkynNonmaximal}. Rinc\'on~\cite{RinconTensorProblem}
discusses the problem of finding and describing the tensor products
of given factors.

In a nonempty simple matroid $M$, we call a circuit $C$ \emph{linking} if two of its
elements cannot be joined by a chain of circuits of size less than
$|C|$, where consecutive circuits in the chain intersect.
The \emph{linking graph} $\Gamma(M)$ has vertex set $E(M)$, with two
distinct elements adjacent if they lie in a common linking circuit.
Every matroid isomorphism $M\to N$ induces a graph isomorphism
$\Gamma(M)\to\Gamma(N)$. Our first main result shows that the factors
alone determine the linking graph of an abstract tensor product of
connected simple matroids. Thus any two such products $P$ and $P'$ of
$M_1,\ldots,M_d$ satisfy $\Gamma(P)=\Gamma(P')$ on the labelled ground
set $\prod_{i=1}^d E(M_i)$, even when $P$ and $P'$ are nonisomorphic.
The following theorem
identifies this common graph as the Cartesian product (denoted by
$\square$) of the linking graphs of the factors.

\begin{theorem}\label{thm:linking-graph-intro}
Let $P$ be an abstract tensor product of connected simple matroids
$M_1,\ldots,M_d$. Then
\begin{equation}\label{eq:linking-circuit-product}
 \Gamma(P)=\Gamma(M_1)\square\cdots\square\Gamma(M_d).
\end{equation}
\end{theorem}

Every connected simple matroid $P$ of rank at least two admits a
tensor-prime factorization, since any factorization with the largest
possible number of nontrivial factors is tensor-prime.
By \cref{thm:linking-graph-intro}, any two such factorizations give
Cartesian factorizations of the same connected graph $\Gamma(P)$.
We use the uniqueness of Cartesian prime factorization~\cite{HammackImrichKlavzar,Sabidussi}
to prove the following theorem.

\begin{theorem}\label{thm:prime-intro}
Let $P$ be a connected simple matroid of rank at least two,
and let $M_1,\ldots,M_d$ and $N_1,\ldots,N_s$ be two
tensor-prime factorizations of $P$. Then $s=d$, and there
is a permutation $\pi$ of $\{1,\ldots,d\}$ such that
$N_j\cong M_{\pi(j)}$ for all $1\le j\le d$.
\end{theorem}

In a tensor factorization of $P$, fixing all coordinates except $i$
gives a fibre in direction $i$. For each $i$, these fibres partition
$E(P)$. For $P$ as in \cref{thm:prime-intro}, the fibre partitions of a
tensor-prime factorization are unique up to reordering. Every tensor
factorization into nontrivial factors is obtained by grouping the
prime coordinates (\cref{cor:prime-regrouping}). Crapo and
Schmitt~\cite{CrapoSchmitt} proved an analogous uniqueness theorem for
the free product of matroids.

For a matrix $A$ over a field $\F$, write $M_{\F}[A]$ for its column
matroid and use $\otimes$ for the Kronecker product.
If $A_i$ is an $\F$-representation of $M_i$ for each $i$, then
$M_{\F}[A_1\otimes\cdots\otimes A_d]$ is an abstract tensor product of
$M_1,\ldots,M_d$, called a \emph{represented tensor product}. This
product may depend on the choice of the $A_i$~\cite{Anderson}.
Given an $\F$-representation $R$ of a matroid $P$, we ask whether
every tensor factorization of $P$ can be realized by a Kronecker
product over $\F$ projectively equivalent to $R$. Brakensiek
et al.~\cite{BrakensiekTensorRigidity} established a duality between the
generic tensor product of two uniform matroids in characteristic zero
and bipartite rigidity. For two simple uniform factors of corank at least
two, the dual of an abstract tensor product is an abstract bipartite
rigidity matroid~\cite{CruickshankEtAl}. If the product is
$\F$-representable, Tyomkyn's theorem gives a standard bipartite rigidity
matrix for its dual over $\F$~\cite[Theorem~1.2]{Tyomkyn}. We prove the following result
for connected simple representable matroids.

\begin{theorem}\label{thm:representation-intro}
Let $P$ be a connected simple $\F$-representable matroid.
Then the factors $M_1,\ldots,M_d$ in any tensor factorization of $P$
are connected, simple, and $\F$-representable. Moreover, every
$\F$-representation of $P$ is projectively equivalent to
$A_1\otimes\cdots\otimes A_d$ for some $\F$-representations $A_i$ of $M_i$.
\end{theorem}

Together with the result of Fu, Ma, and Wang~\cite{FuMaWang} on
graphic tensor products of binary matroids,
\cref{thm:representation-intro} implies that every nontrivial connected
simple graphic matroid is tensor-prime (\cref{thm:main}). For a connected
simple $\F$-representable matroid, we also determine its automorphism
group when each tensor-prime factor has a unique $\F$-representation
up to projective equivalence (\cref{cor:regular-aut}). For related results on another
matroid product, see Lim~\cite{Lim}.

We prove the product formula for linking graphs in \cref{sec:linking-graphs}
and use it in \cref{sec:general-prime-core} to prove uniqueness of
tensor-prime factorization. In \cref{sec:tensor-representations}, we
prove the representation theorem and apply it to graphic matroids and
automorphism groups of tensor products.

\section{Linking graphs of tensor products}
\label{sec:linking-graphs}

We follow Oxley~\cite{Oxley} for matroid terminology and notation.
In particular, for a matroid $M$ and a subset $X\subseteq E(M)$,
we write $M|X$ for the restriction of $M$ to $X$.
All tensor products considered below have nonempty ground sets.
A nonempty matroid $M$ is \emph{connected} if it admits no decomposition
as a direct sum of two nonempty matroids. Equivalently, any two distinct
elements of $E(M)$ lie in a common circuit~\cite[Proposition~4.1.3]{Oxley}.

\begin{lemma}\label[lemma]{lem:connected-circuit-chains}
A nonempty matroid $M$ is connected if and only if, for any distinct
$e,f\in E(M)$, there is a chain of circuits
$C_1,\ldots,C_m$ of $M$ with $e\in C_1$, $f\in C_m$, and
$C_j\cap C_{j+1}\ne\varnothing$ for all $1\le j<m$.
\end{lemma}

\begin{proof}
If $M$ is connected, a circuit containing $e$ and $f$ gives a chain of
length one. If $M$ is disconnected, write $M=M_1\oplus M_2$ with both
summands nonempty. Choose $e\in E(M_1)$ and $f\in E(M_2)$ and suppose
that $C_1,\ldots,C_m$ is a chain joining $e$ to $f$. Each circuit of $M$
lies in one summand, so $e\in C_1$ gives $C_1\subseteq E(M_1)$.
For $j<m$, if $C_j\subseteq E(M_1)$, then $C_{j+1}$ meets $E(M_1)$ at an
element of $C_j\cap C_{j+1}$, so $C_{j+1}\subseteq E(M_1)$ as well.
Repeating this step gives $C_m\subseteq E(M_1)$, contrary to
$f\in C_m\cap E(M_2)$.
\end{proof}

Let $P$ have a tensor factorization into $M_1,\ldots,M_d$.
For $1\le i\le d$, a \emph{coordinate fibre} in direction $i$ is the set
of tuples obtained by fixing all coordinates except $i$. Suppose that the fixed
entries $a_j\in E(M_j)$, $j\ne i$, are nonloops. For $X\subseteq E(M_i)$,
put $Z_i=X$ and $Z_j=\{a_j\}$ for $j\ne i$. By \eqref{eq:tensor-factorization},
\begin{equation}\label{eq:coordinate-fibre-rank}
 r_P\!\left(\prod_{j=1}^d Z_j\right)
 =r_{M_i}(X)\prod_{j\ne i}r_{M_j}(\{a_j\})=r_{M_i}(X).
\end{equation}
Thus the restriction of $P$ to the fibre is $M_i$ under the
identification given by coordinate $i$.

\Needspace{4\baselineskip}
\begin{lemma}\label[lemma]{lem:simple}
Let $P$ be a matroid of positive rank with a tensor factorization
into $M_1,\ldots,M_d$. Then
\begin{enumerate}[label=\textit{(\roman*)},leftmargin=*,nosep]
\item $P$ is simple if and only if each $M_i$ is simple.
\item $P$ is connected if and only if each $M_i$ is connected.
\end{enumerate}
\end{lemma}

\begin{proof}
\textit{(i)} By \eqref{eq:tensor-factorization}, $r(P)=\prod_{i=1}^d r(M_i)$,
so each $M_i$ has positive rank. For each $i$, fixing nonloops in the
other coordinates gives a restriction of $P$ isomorphic to $M_i$ by
\eqref{eq:coordinate-fibre-rank}. Thus each $M_i$ is simple if $P$ is
simple. Conversely, suppose that each $M_i$ is simple. For any
$x=(x_1,\ldots,x_d)$ and $y=(y_1,\ldots,y_d)$ in $E(P)$, the set
$\{x_i,y_i\}$ is independent in $M_i$ for each $i$. By
\eqref{eq:tensor-factorization},
\[
 r_P\!\left(\prod_{i=1}^d\{x_i,y_i\}\right)
 =\prod_{i=1}^d|\{x_i,y_i\}|.
\]
Hence $\prod_{i=1}^d\{x_i,y_i\}$ is independent, so its subset
$\{x,y\}$ is independent. Thus $P$ is simple.

\textit{(ii)} If $M_i$ is disconnected, choose a partition
$E(M_i)=X\sqcup Y$ into nonempty sets with
$r_{M_i}(X)+r_{M_i}(Y)=r(M_i)$. Put $Z=\prod_{k\ne i}E(M_k)$
and write $E(P)=(X\times Z)\sqcup(Y\times Z)$ with coordinate $i$
first. By \eqref{eq:tensor-factorization},
\[
 r_P(X\times Z)+r_P(Y\times Z)
 =\bigl(r_{M_i}(X)+r_{M_i}(Y)\bigr)\prod_{k\ne i}r(M_k)
 =r(P).
\]
Thus $P$ is disconnected. Conversely, if each $M_i$ is connected,
then the factors are loopless since they have positive rank.
For distinct $x,y\in E(P)$, consider the sequence
\[
 x=(x_1,\ldots,x_d),\quad (y_1,x_2,\ldots,x_d),\quad\ldots,\quad
 (y_1,\ldots,y_d)=y,
\]
omitting repetitions. Each consecutive pair lies in a common circuit in
its fibre by \eqref{eq:coordinate-fibre-rank} and connectedness of the
factors. Choosing one such circuit for each pair gives a chain from $x$
to $y$, since the circuits for successive pairs share the middle tuple.
Thus $P$ is connected by \cref{lem:connected-circuit-chains}.
\end{proof}

Fix a tensor factorization of $P$ into $M_1,\ldots,M_d$, and
choose $a=(a_1,\ldots,a_d)\in E(P)$.
For each nonempty $I\subseteq\{1,\ldots,d\}$, let $P_I(a)$ be the restriction of
$P$ to the tuples $x\in E(P)$ with $x_j=a_j$ for all $j\notin I$.
Identify its ground set with $\prod_{i\in I}E(M_i)$ by projecting onto
the coordinates in $I$.
For connected factors, tensor coordinates can be regrouped~\cite[extended version, Lemmas~4.7 and~4.9]{BercziEtAlFull},
as made precise in the following lemma.

\begin{lemma}\label[lemma]{lem:abstract-grouping}
Let $P$ be an abstract tensor product of connected loopless matroids
$M_1,\ldots,M_d$.
For every nonempty $I\subseteq\{1,\ldots,d\}$, the matroid $P_I(a)$
is independent of $a$. If
$\{1,\ldots,d\}=I_1\sqcup\cdots\sqcup I_s$ is a partition into nonempty sets,
then
\[
 \begin{gathered}
 r_P(Y_1\times\cdots\times Y_s)
   =\prod_{j=1}^s r_{P_{I_j}(a)}(Y_j),\quad
 \text{for all }Y_j\subseteq\prod_{i\in I_j}E(M_i),\ 1\le j\le s.
 \end{gathered}
\]
\end{lemma}

\begin{proof}
The case $d=1$ is immediate, so assume $d\ge2$.
If $I=\{1,\ldots,d\}$, then $P_I(a)=P$. Otherwise, choose an index
$j$ with $1\le j\le d$ and $j\notin I$. By permuting the coordinates, we may
assume that $j=d$.
Put $S=\prod_{i<d}E(M_i)$ and let $Y\subseteq S$.
For a circuit $C$ of $M_d$ and $f\in C$, the set
$C\setminus\{f\}$ is independent. Thus \eqref{eq:tensor-factorization}
makes $P|(S\times(C\setminus\{f\}))$ the direct sum of its
restrictions to $S\times\{k\}$ for $k\in C\setminus\{f\}$.
For each $y\in Y$, the set $\{y\}\times C$ is a circuit of $P$ by
\eqref{eq:coordinate-fibre-rank}, so $\{y\}\times(C\setminus\{f\})$
spans $(y,f)$. Thus $Y\times(C\setminus\{f\})$ spans $Y\times C$,
and the direct sum gives
\[
 r_P(Y\times C)
 =\sum_{k\in C\setminus\{f\}}r_P(Y\times\{k\}).
\]
Comparing this identity for different elements of $C$ and using
connectedness of $M_d$ shows that $r_P(Y\times\{f\})$ is
independent of $f$. This applies when the coordinates outside
$I\cup\{d\}$ in $Y$ are fixed at their values in $a$. Thus the ranks
in $P_I(a)$ are independent of $a_d$. Since $j\notin I$ was arbitrary,
changing the fixed values one at a time proves that $P_I(a)$ is
independent of $a$. We henceforth denote this matroid by $P_I$.

Fix a partition $\{1,\ldots,d\}=I_1\sqcup\cdots\sqcup I_s$ into nonempty sets.
The case $s=1$ follows from $P_{I_1}=P$, so assume $s\ge2$.
After permuting the factors and their coordinates, we may assume that
$I_j=\{i_{j-1}+1,\ldots,i_j\}$ for $1\le j\le s$, where
$0=i_0<i_1<\cdots<i_s=d$. For each $j$, choose a basis $B_j$ of $P_{I_j}$. Fix $b_2\in B_2,\ldots,b_s\in B_s$ and let $F$ be the
resulting fibre. Since $B_1$ spans $P_{I_1}$,
\[
 B_1\times\{b_2\}\times\cdots\times\{b_s\}
 \subseteq \operatorname{cl}_{P|F}(B_1\times\{b_2\}\times\cdots\times\{b_s\})
 = E(P_{I_1})\times\{b_2\}\times\cdots\times\{b_s\}.
\]
Taking the union over all choices of $b_2,\ldots,b_s$ gives
\[
 E(P_{I_1})\times B_2\times\cdots\times B_s
 \subseteq\operatorname{cl}_P(B_1\times\cdots\times B_s).
\]
Now fix $c_1\in E(P_{I_1})$ and $c_k\in B_k$ for $3\le k\le s$.
Then $\{c_1\}\times B_2\times\{c_3\}\times\cdots\times\{c_s\}$
lies in $\operatorname{cl}_P(B_1\times\cdots\times B_s)$. Since $B_2$
spans $P_{I_2}$, we may replace $B_2$ by $E(P_{I_2})$ and take the
union over all choices of $c_1,c_3,\ldots,c_s$ to obtain
$
 E(P_{I_1})\times E(P_{I_2})\times B_3\times\cdots\times B_s
 \subseteq\operatorname{cl}_P(B_1\times\cdots\times B_s).
$
Repeating this argument for the remaining bases shows that
$B_1\times\cdots\times B_s$ spans $P$. By
\eqref{eq:tensor-factorization} with singletons outside $I_j$,
\[
 |B_1\times\cdots\times B_s|=\prod_{j=1}^s r(P_{I_j})
 =\prod_{i=1}^d r(M_i)=r(P),
\]
so $B_1\times\cdots\times B_s$ is a basis of $P$.

For arbitrary $Y_j\subseteq E(P_{I_j})$, choose a basis $J_j$ of
$P_{I_j}|Y_j$. The same argument, with $J_j$ in place of $B_j$
and $Y_j$ in place of $E(P_{I_j})$, shows that
$J_1\times\cdots\times J_s$ spans $Y_1\times\cdots\times Y_s$.
Each $J_j$ extends to a basis of $P_{I_j}$, so their product is
contained in a basis of $P$ by the preceding paragraph. It is therefore
independent and has cardinality
$\prod_{j=1}^s r_{P_{I_j}}(Y_j)$, which proves the stated rank identity.
\end{proof}

For a partition $\{1,\ldots,d\}=I_1\sqcup\cdots\sqcup I_s$ into nonempty
sets, we call the resulting factorization of $P$ into
$P_{I_1},\ldots,P_{I_s}$ the \emph{regrouping} associated with that
partition.

\begin{lemma}\label[lemma]{lem:circuit-projections}
Let $P$ be an abstract tensor product of matroids $M_1,\ldots,M_d$,
and let $C$ be a circuit of $P$. For $1\le i\le d$, put
\[
 X_i=\{x_i:(x_1,\ldots,x_d)\in C\}\subseteq E(M_i).
\]
Then each restriction $M_i|X_i$ is connected.
\end{lemma}

\begin{proof}
For $d=1$, $X_1$ is a circuit of $M_1$, so $M_1|X_1$ is connected.
If the conclusion fails, then by symmetry we may assume that
$M_1|X_1$ is disconnected. Put $Y=X_2\times\cdots\times X_d$
and let $A_1,\ldots,A_t$ be the ground sets of the connected components
of $M_1|X_1$, where $t\ge2$. Their ranks sum to $r_{M_1}(X_1)$,
so \eqref{eq:tensor-factorization} gives
\[
 \sum_{j=1}^t r_P(A_j\times Y)
 =\Bigl(\sum_{j=1}^t r_{M_1}(A_j)\Bigr)\prod_{i=2}^d r_{M_i}(X_i)
 =r_{M_1}(X_1)\prod_{i=2}^d r_{M_i}(X_i)
 =r_P(X_1\times Y).
\]
Since the sets $A_j\times Y$ partition $X_1\times Y$, this equality gives
\[
 P|(X_1\times Y)=\bigoplus_{j=1}^t\bigl(P|(A_j\times Y)\bigr).
\]
The circuit $C$ therefore lies in $A_j\times Y$ for some $j$ with $1\le j\le t$.
Taking first coordinates gives $X_1=A_j$, contradicting $t\ge2$.
\end{proof}

For a nonempty simple matroid $M$ and an integer $\ell\ge0$,
define an equivalence relation $\sim_\ell$ on $E(M)$ by declaring
$e\sim_\ell f$ if $e=f$ or if there are circuits $C_1,\ldots,C_m$ of $M$,
each of size at most $\ell$, such that $e\in C_1$, $f\in C_m$, and
$C_i\cap C_{i+1}\ne\varnothing$ for $1\le i<m$. Let $\Pi_\ell(M)$ be the
partition of $E(M)$ into the equivalence classes of $\sim_\ell$.
If $e\in E(M)$ lies in no circuit of cardinality at most $\ell$,
then $\{e\}\in\Pi_\ell(M)$.
A circuit $C$ of size $\ell$ is therefore linking if and only if it
meets at least two parts of $\Pi_{\ell-1}(M)$. Recall that two distinct
elements are adjacent in $\Gamma(M)$ if and only if they lie in a common
linking circuit.

\begin{corollary}\label[corollary]{cor:circuit-filtration-product}
For any integer~$\ell\ge0$ and any abstract tensor product $P$ of
simple matroids $M_1,\ldots,M_d$,
\[
 \Pi_\ell(P)=\{U_1\times\cdots\times U_d:
       U_i\in\Pi_\ell(M_i)\text{ for all }1\le i\le d\}.
\]
\end{corollary}

\begin{proof}
Let $C$ be a circuit of $P$ with $|C|\le\ell$, and let $X_i$ be
its projection onto $E(M_i)$ for $1\le i\le d$. By
\cref{lem:circuit-projections}, $M_i|X_i$ is connected. Thus any two
distinct elements of $X_i$ lie in a circuit contained in $X_i$, of
size at most $|X_i|\le |C|\le\ell$. Hence $X_i$ is contained in a
part $U_i$ of $\Pi_\ell(M_i)$, and $C\subseteq U_1\times\cdots\times U_d$.
The sets $U_1\times\cdots\times U_d$ are pairwise disjoint, so a chain
of intersecting circuits of cardinality at most $\ell$ lies in a single
set $U_1\times\cdots\times U_d$. Every part of $\Pi_\ell(P)$ is
therefore contained in one set $U_1\times\cdots\times U_d$.

Conversely, choose $U_i\in\Pi_\ell(M_i)$ for $1\le i\le d$. Fix a
coordinate $i$ and choose $z_j\in U_j$ for $j\ne i$. For each circuit $D$ of $M_i$ with
$|D|\le\ell$, the set $\{z_1\}\times\cdots\times D\times\cdots\times\{z_d\}$
is a circuit of $P$ by \eqref{eq:coordinate-fibre-rank}. The definition
of $\Pi_\ell(M_i)$ therefore shows that all elements of
$\{z_1\}\times\cdots\times U_i\times\cdots\times\{z_d\}$ lie in one
part of $\Pi_\ell(P)$.
For $x=(x_1,\ldots,x_d)$ and $y=(y_1,\ldots,y_d)$ in
$U_1\times\cdots\times U_d$, put
\[
 F_i=\{y_1\}\times\cdots\times\{y_{i-1}\}\times U_i
     \times\{x_{i+1}\}\times\cdots\times\{x_d\}
 \qquad\text{for }1\le i\le d.
\]
Each $F_i$ lies in one part of $\Pi_\ell(P)$, and for $1\le i<d$ the
sets $F_i$ and $F_{i+1}$ meet at $(y_1,\ldots,y_i,x_{i+1},\ldots,x_d)$.
Thus all the sets $F_i$ lie in the same part. Since $x\in F_1$ and
$y\in F_d$, $x$ and $y$ lie in that part. Every set
$U_1\times\cdots\times U_d$ is therefore contained in a part of
$\Pi_\ell(P)$, and every part of $\Pi_\ell(P)$ is contained in a set
$U_1\times\cdots\times U_d$. The two partitions are equal.
\end{proof}

\begin{proposition}\label[proposition]{prop:linking-circuit-product}
	Let $P$ be an abstract tensor product of connected simple matroids
	$M_1,\ldots,M_d$. The linking circuits of $P$ are exactly the sets
	$
	\{x_1\}\times\cdots\times C_i
	\times\cdots\times\{x_d\},
	$
	where $1\le i\le d$, $C_i$ is a linking circuit of $M_i$, and
	$x_j\in E(M_j)$ for all $j\ne i$.
\end{proposition}

\begin{proof}
The case $d=1$ is immediate. For $d=2$, write $M=M_1$ and
$N=M_2$. We first determine the linking circuits of $P$.
Let $C$ be a linking circuit of $P$ with $|C|=\ell$.
Let $X\subseteq E(M)$ consist of the first coordinates occurring
in $C$, and let $Y\subseteq E(N)$ consist of the second coordinates.
By symmetry, we may assume that $X$ meets at least two parts of
$\Pi_{\ell-1}(M)$. Indeed, if $X\subseteq U$ and $Y\subseteq V$ for
some $U\in\Pi_{\ell-1}(M)$ and $V\in\Pi_{\ell-1}(N)$, then $C$ would
lie in the part $U\times V$ of $\Pi_{\ell-1}(P)$ by
\cref{cor:circuit-filtration-product}, contrary to $C$ being a linking circuit. Choose $e,e'\in X$ in
different parts. By \cref{lem:circuit-projections}, $M|X$ is connected,
so it has a circuit $D$ containing $e$ and $e'$.
Since every circuit of $M$ of size less than $\ell$ lies in a single
part of $\Pi_{\ell-1}(M)$, we have $|D|\ge\ell$.
As $|D|\le |X|\le |C|=\ell$, we have $D=X$. Thus $X$ is a linking
circuit of $M$ of size $\ell$.
Since $|X|=|C|$, each $e\in X$ is the first coordinate of a
unique element $(e,f_e)\in C$, so $C=\{(e,f_e):e\in X\}$.
Fix $e_0\in X$, put $f_0=f_{e_0}$ and $X_0=X\setminus\{e_0\}$,
and define
\[
 C_0=X\times\{f_0\},\qquad
 S=(C\cup C_0)\setminus\{(e_0,f_0)\}.
\]
By \eqref{eq:coordinate-fibre-rank}, $C_0$ is a circuit of $P$.
Since $X_0$ is independent, \eqref{eq:tensor-factorization} gives
\[
 P|(X_0\times Y)=\bigoplus_{e\in X_0}\bigl(P|(\{e\}\times Y)\bigr).
\]
Each matroid $P|(\{e\}\times Y)$ is isomorphic to $N|Y$.
The set $S$ is contained in $X_0\times Y$ and meets
$\{e\}\times Y$ in the points $(e,f_e)$ and $(e,f_0)$, possibly equal.
Since $N$ is simple, every set $S\cap(\{e\}\times Y)$ is
independent. The direct sum therefore shows that $S$ is independent.
If $C\ne C_0$, the circuit elimination axiom applied at
$(e_0,f_0)\in C\cap C_0$ gives a circuit contained in $S$,
a contradiction. Hence $C=C_0=X\times\{f_0\}$.

Conversely, let $D$ be a linking circuit of $M$ and let
$f\in E(N)$. By \eqref{eq:coordinate-fibre-rank},
$D\times\{f\}$ is a circuit of $P$.
By \cref{cor:circuit-filtration-product}, no part of
$\Pi_{|D|-1}(P)$ contains $D\times\{f\}$, so
$D\times\{f\}$ is linking.
Similarly, $\{e\}\times D'$ is a linking circuit of $P$
for every linking circuit $D'$ of $N$ and every $e\in E(M)$.
Thus the linking circuits of $P$ are exactly the sets
$D\times\{f\}$ and $\{e\}\times D'$, where $D,D'$ are linking
circuits of $M,N$, respectively, and $e\in E(M)$, $f\in E(N)$.

For $d>2$, put $Q=P_{\{1,\ldots,d-1\}}$.
By \cref{lem:simple,lem:abstract-grouping}, $Q$ is connected
and simple, $P$ is an abstract tensor product of $Q,M_d$,
and $Q$ has factors $M_1,\ldots,M_{d-1}$.
The result follows by applying the case of two factors to $Q$ and $M_d$
and the induction hypothesis to $Q$.
\end{proof}

For graphs $G_1,\ldots,G_d$, the Cartesian product
$G_1\square\cdots\square G_d$ has vertex set
$\prod_{i=1}^d V(G_i)$. Two vertices $(x_1,\ldots,x_d)$ and
$(y_1,\ldots,y_d)$ are adjacent if and only if they agree in all
but one coordinate $j$, and $x_j$ and $y_j$ are adjacent in $G_j$.

\begin{proof}[\normalfont\bfseries Proof of \cref{thm:linking-graph-intro}]
By \cref{prop:linking-circuit-product}, two distinct elements of $E(P)$
lie in a common linking circuit precisely when they agree outside one
coordinate $i$ and their $i$th entries lie in a common linking circuit
of $M_i$. This is exactly the adjacency rule for
$\Gamma(M_1)\square\cdots\square\Gamma(M_d)$.
\end{proof}

\section{Uniqueness of tensor-prime factorization}
\label{sec:general-prime-core}

A graph $G$ with at least two vertices is \emph{prime with respect to
the Cartesian product} if every factorization $G\cong H\square K$
has a factor with only one vertex.
Every connected graph has a unique factorization into prime
graphs, up to isomorphism and permutation of the factors~\cite{Sabidussi}.
More precisely, let $X_1,\ldots,X_d$ be connected prime graphs.
Every Cartesian factorization of $X_1\square\cdots\square X_d$
into factors with at least two vertices is obtained, after
relabelling the vertices of those factors, by grouping the
coordinates according to a partition of $\{1,\ldots,d\}$~\cite[Theorem~6.8]{HammackImrichKlavzar}.

\begin{theorem}\label{thm:linking-graph-components}
Let $M$ be a nonempty simple matroid. Then $M$ is connected if and only
if $\Gamma(M)$ is connected.
\end{theorem}

\begin{proof}
We prove by induction on $\ell$ that any two distinct elements $e,f$ in
the same part of $\Pi_\ell(M)$ can be joined by a chain of linking
circuits of size at most $\ell$. For $\ell=0$, every part is a singleton.
Suppose the claim holds for $\ell-1$.
If $e,f$ lie in the same part of $\Pi_{\ell-1}(M)$, the induction
hypothesis already gives the required chain.
Otherwise, since $e\sim_\ell f$, choose a chain $C_1,\ldots,C_m$ of
circuits of size at most $\ell$ joining $e$ to $f$.
Put $x_0=e$ and $x_m=f$, and choose $x_i\in C_i\cap C_{i+1}$
for $1\le i<m$. If $x_{i-1}$ and $x_i$ lie in different parts of
$\Pi_{\ell-1}(M)$, then $C_i$ meets both parts. As every circuit of
size less than $\ell$ lies in a single part of $\Pi_{\ell-1}(M)$, $C_i$ has size
$\ell$ and is linking. Within a single part, the induction hypothesis
joins $x_{i-1}$ to $x_i$ by linking circuits of size at most $\ell-1$
whenever the two points are distinct. Following $x_0,\ldots,x_m$ in
order and skipping consecutive equal points gives the required chain.

If $M$ is connected, then $\Pi_{|E(M)|}(M)=\{E(M)\}$ by
\cref{lem:connected-circuit-chains}. By the claim, any two distinct
elements can be joined by a chain of linking circuits, so $\Gamma(M)$
is connected. Conversely, choosing a linking circuit
for each edge of a path in $\Gamma(M)$ gives a chain of circuits
joining its endpoints. Thus if $\Gamma(M)$ is connected, so is $M$ by
\cref{lem:connected-circuit-chains}.
\end{proof}

\begin{proof}[\normalfont\bfseries Proof of \cref{thm:prime-intro}]
Since $P$ is connected, $\Gamma(P)$ is connected by
\cref{thm:linking-graph-components}.
Let $\Gamma(P)\cong G_1\square\cdots\square G_t$ be the unique
Cartesian prime factorization of $\Gamma(P)$ and identify $E(P)$ with $\prod_{k=1}^t V(G_k)$.
By \cref{lem:simple}, each $M_i$ and each $N_j$ is connected and
simple. Applying \cref{thm:linking-graph-intro} to the two
tensor factorizations gives
\[
 \Gamma(P)\cong\Gamma(M_1)\square\cdots\square\Gamma(M_d)
 \cong\Gamma(N_1)\square\cdots\square\Gamma(N_s).
\]
As noted above, the two Cartesian factorizations are obtained by
grouping $G_1,\ldots,G_t$ according to the partitions
\[
 \{1,\ldots,t\}=U_1\sqcup\cdots\sqcup U_d
       =V_1\sqcup\cdots\sqcup V_s,
\]
where $U_i$ and $V_j$ are the index sets of the prime graph
factors forming $\Gamma(M_i)$ and $\Gamma(N_j)$, respectively.
Let $a=(a_1,\ldots,a_t)\in E(P)$.
The fibre through $a$ in direction $M_i$ consists of all
$x=(x_1,\ldots,x_t)\in E(P)$ with $x_k=a_k$ whenever
$1\le k\le t$ and $k\notin U_i$.
The fibre through $a$ in direction $N_j$ is given by the same
condition with $V_j$ in place of $U_i$.

We show that each $U_i$ is contained in some $V_j$.
If this fails for $U_i$, we can use the two factorizations of $P$
to decompose $M_i$ into two nontrivial tensor factors.
Since $U_i$ meets at least two parts of the partition $V_1,\ldots,V_s$,
we may assume that $V_1=\{1,\ldots,m\}$, where $m=|V_1|$, and that both
$U_i\cap V_1$ and $U_i\setminus V_1$ are nonempty.
Let $Q$ be the restriction of $P$ obtained by fixing the first $m$
coordinates at $a_1,\ldots,a_m$, with ground set
$\prod_{k=m+1}^t V(G_k)$ under coordinate projection.
By \cref{lem:abstract-grouping}, $P$ has a tensor factorization into
$N_1$ and $Q$. For $x\in E(P)$, write $x=(y,z)$ with $y=(x_k)_{k=1}^m\in E(N_1)$
and $z=(x_k)_{k=m+1}^t\in E(Q)$. The fibre through $a$ in direction
$M_i$ fixes $x_k=a_k$ for all $k\notin U_i$, so it is $A\times B$, where
\[
 \begin{aligned}
 A&=\{y\in E(N_1):y_k=a_k
       \text{ whenever }1\le k\le m\text{ and }k\notin U_i\},\\
 B&=\{z\in E(Q):z_k=a_k
       \text{ whenever }m<k\le t\text{ and }k\notin U_i\}.
 \end{aligned}
\]
By \eqref{eq:coordinate-fibre-rank}, $P|(A\times B)\cong M_i$.
Since $U_i\cap V_1$ and $U_i\setminus V_1$ are nonempty
and each $G_k$ has at least two vertices,
$|A|=\prod_{k\in U_i\cap V_1}|V(G_k)|>1$ and
$|B|=\prod_{k\in U_i\setminus V_1}|V(G_k)|>1$.
For all $X\subseteq A$ and $Y\subseteq B$,
\eqref{eq:tensor-factorization} gives
\[
 r_{P|(A\times B)}(X\times Y)
 =r_{N_1|A}(X)\,r_{Q|B}(Y).
\]
Thus $M_i$ has a tensor factorization into the nontrivial
matroids $N_1|A$ and $Q|B$, a contradiction.
Each $U_i$ is therefore contained in some $V_j$. Since the $N_j$ are
also tensor-prime, each $V_j$ is contained in some $U_i$ by symmetry.
The two partitions therefore coincide, and by
\eqref{eq:coordinate-fibre-rank} the corresponding fibre
restrictions give isomorphic factors. Then $s=d$, and there is
a permutation $\pi$ of $\{1,\ldots,d\}$ such that $N_j\cong M_{\pi(j)}$
for all $1\le j\le d$.
\end{proof}

\begin{corollary}\label[corollary]{cor:prime-regrouping}
Let $P$ be a connected simple matroid of rank at least two,
and let $M_1,\ldots,M_d$ be a tensor-prime factorization of $P$.
Then every tensor factorization of $P$ into nontrivial factors
is a regrouping of $M_1,\ldots,M_d$.
\end{corollary}

\begin{proof}
Let $N_1,\ldots,N_s$ be any tensor factorization of $P$ into
nontrivial factors. Since the $M_i$ are tensor-prime, the
containment argument in the proof of \cref{thm:prime-intro}
shows that each set $U_i$ of prime graph coordinates for $M_i$
is contained in a set $V_j$ for $N_j$. For $1\le j\le s$, put
$I_j=\{i:1\le i\le d\text{ and }U_i\subseteq V_j\}$. The sets $I_1,\ldots,I_s$
partition $\{1,\ldots,d\}$ into nonempty sets.
After relabelling, the $j$th coordinate in the factorization
into $N_1,\ldots,N_s$ is the tuple of coordinates indexed by
$I_j$ in the factorization into $M_1,\ldots,M_d$.
Thus $N_j\cong P_{I_j}$ for $1\le j\le s$, and the given
factorization is the regrouping associated with this partition.
\end{proof}

\section{Represented tensor products}
\label{sec:tensor-representations}

Let $A_1,\ldots,A_d$ be matrices over $\F$ representing
$M_1,\ldots,M_d$, respectively, and let $P$ be the matroid
represented by the Kronecker product $A_1\otimes\cdots\otimes A_d$.
Write $(A_i)_{e_i}$ for the column of $A_i$ indexed by $e_i\in E(M_i)$.
The column indexed by $(e_1,\ldots,e_d)$ in the Kronecker product
is $(A_1)_{e_1}\otimes\cdots\otimes(A_d)_{e_d}$.
For $1\le i\le d$, fix $X_i\subseteq E(M_i)$ and choose a basis
from the columns of $A_i$ indexed by $X_i$. Taking the tensor
products of one column from each of these bases gives a basis
of the span of the columns of $A_1\otimes\cdots\otimes A_d$
indexed by $X_1\times\cdots\times X_d$. Hence
\[
 r_P(X_1\times\cdots\times X_d)=\prod_{i=1}^d r_{M_i}(X_i).
\]
Thus $P$ is an abstract tensor product of $M_1,\ldots,M_d$
by \eqref{eq:tensor-factorization}.

Let $X$ and $Y$ be matrices over $\F$ with the same column labels.
We call $X$ and $Y$ \emph{projectively equivalent} if $Y=WX\Delta$ for
an invertible matrix $W$ and an invertible diagonal matrix $\Delta$~\cite[Proposition~6.3.12]{Oxley}. The transformation $X\mapsto WX\Delta$
preserves the rank of each set of columns, so $M_{\F}[X]=M_{\F}[Y]$.

\begin{proof}[\normalfont\bfseries Proof of \cref{thm:representation-intro}]
Fix any tensor factorization of $P$ into $M_1,\ldots,M_d$.
By \cref{lem:simple}, each $M_i$ is connected and simple.
Equation~\eqref{eq:coordinate-fibre-rank} identifies $M_i$ with a
restriction of $P$, so $M_i$ is $\F$-representable.

Let $R$ be any $\F$-representation of $P$ with columns indexed by
the given product $\prod_{i=1}^d E(M_i)$.
If $d=1$, take $A_1=R$. For $d=2$, write $M,N$ for the two factors.
To obtain columns of the form $a_e\otimes b_f$, we first construct a
representation $U_e$ of $N$ from each fibre $\{e\}\times E(N)$.
Choose bases $I$ of $M$ and $J$ of $N$. Since $I\times J$ is a basis
of $P$ by \eqref{eq:tensor-factorization}, an invertible row transformation
makes the columns of $R$ indexed by $I\times J$ the identity matrix.
Index the rows by $I\times J$ and write $R_{(e,f)}$ for the column
at $(e,f)$. Identify $\F^{I\times J}$ with $\F^I\otimes\F^J$ by taking
$R_{(i,j)}=\varepsilon_i\otimes\eta_j$ for $(i,j)\in I\times J$,
where $\varepsilon_i\in\F^I$ and $\eta_j\in\F^J$ are the standard
basis vectors at $i$ and $j$. By \eqref{eq:coordinate-fibre-rank},
for each $e\in E(M)$ there is a unique matrix
$U_e=\bigl(u_e(j,f)\bigr)_{j\in J,\,f\in E(N)}$ over $\F$ such that
\[
 R_{(e,f)}=\sum_{j\in J}u_e(j,f)R_{(e,j)}
 \qquad\text{for all }f\in E(N).
\]
Write $(U_e)_f=\bigl(u_e(j,f)\bigr)_{j\in J}$ for the column indexed by $f$.
Since the columns of $R$ on $\{e\}\times E(N)$ represent $N$ by
\eqref{eq:coordinate-fibre-rank}, the matrix $U_e$ also represents $N$,
with $(U_e)_j=\eta_j$ for $j\in J$. In particular, for $i\in I$ and
$f\in E(N)$,
\[
 R_{(i,f)}
 =\varepsilon_i\otimes\Bigl(\sum_{j\in J}u_i(j,f)\,\eta_j\Bigr)
 =\varepsilon_i\otimes(U_i)_f.
\]

Fix $i_0\in I$ and write $B:=U_{i_0}=(b_f)_{f\in E(N)}$.
We show that for each $i\in I$ there are invertible diagonal matrices
$W_i$ and $\Delta_i$ such that $W_iU_i\Delta_i=B$.
For $i\ne i_0$, since $M$ is connected, choose a circuit $C$ of $M$
containing $i$ and $i_0$, and put $C_0=C\setminus\{i_0\}$.
For each $f\in E(N)$, the set $C\times\{f\}$ is a circuit of $P$ by
\eqref{eq:coordinate-fibre-rank}, so there are nonzero scalars
$\lambda(e,f)$, $e\in C_0$, such that
\begin{equation}\label{eq:descent-first-fibre}
 R_{(i_0,f)}=\sum_{e\in C_0}\lambda(e,f)R_{(e,f)}.
\end{equation}
By the definition of $U_e$ and the circuit relations for $R_{(i_0,j)}$,
$j\in J$, we have
\[
 \sum_{j\in J}B_{jf}\sum_{e\in C_0}\lambda(e,j)R_{(e,j)}
 =\sum_{e\in C_0}\lambda(e,f)\sum_{j\in J}u_e(j,f)R_{(e,j)}.
\]
Since $C_0\times J$ is independent in $P$ by
\eqref{eq:tensor-factorization}, comparing the coefficients of $R_{(i,j)}$
gives
\begin{equation}\label{eq:descent-diagonal-comparison}
 \lambda(i,j)B_{jf}=\lambda(i,f)u_i(j,f)
 \qquad\text{for all }j\in J,\ f\in E(N).
\end{equation}
Set
\[
 W_i=\operatorname{diag}\bigl(\lambda(i,j)^{-1}:j\in J\bigr),
 \qquad
 \Delta_i=\operatorname{diag}\bigl(\lambda(i,f):f\in E(N)\bigr).
\]
By \eqref{eq:descent-diagonal-comparison},
\[
 (W_iU_i\Delta_i)_{jf}
 =\frac{\lambda(i,f)}{\lambda(i,j)}u_i(j,f)
 =B_{jf}.
\]
For $i=i_0$, set $W_{i_0}:=\mathrm{Id}_{|J|}$ and
$\Delta_{i_0}:=\mathrm{Id}_{|E(N)|}$. Thus $W_iU_i\Delta_i=B$ for all $i\in I$.

Write $I=\{i_1,\ldots,i_r\}$ and set $S:=I\times E(N)$.
Let $R_S$ be the submatrix of $R$ consisting of the columns indexed by $S$.
Since $R_{(i,f)}=\varepsilon_i\otimes(U_i)_f$ for all $(i,f)\in S$, we have
\[
 R_S=\left(\varepsilon_{i_1}\otimes U_{i_1},\ldots,
          \varepsilon_{i_r}\otimes U_{i_r}\right)
 =\begin{pmatrix}
 U_{i_1}&0&\cdots&0\\
 0&U_{i_2}&\cdots&0\\
 \vdots&\vdots&\ddots&\vdots\\
 0&0&\cdots&U_{i_r}
 \end{pmatrix}.
\]
Set $W:=\operatorname{diag}(W_{i_1},\ldots,W_{i_r})$ and
$\Delta_S:=\operatorname{diag}(\Delta_{i_1},\ldots,\Delta_{i_r})$.
Let $\Delta$ be the diagonal matrix on $E(M)\times E(N)$ whose
restriction to $S$ is $\Delta_S$ and whose remaining diagonal entries
are $1$. Since $W$ and $\Delta$ are invertible, $R':=WR\Delta$ is
projectively equivalent to $R$. We have
\[
 R'_S=WR_S\Delta_S
 =\begin{pmatrix}
 W_{i_1}U_{i_1}\Delta_{i_1}&\cdots&0\\
 \vdots&\ddots&\vdots\\
 0&\cdots&W_{i_r}U_{i_r}\Delta_{i_r}
 \end{pmatrix}
 =\begin{pmatrix}
 B&\cdots&0\\
 \vdots&\ddots&\vdots\\
 0&\cdots&B
 \end{pmatrix}
 =\mathrm{Id}_{r}\otimes B.
\]
In particular, $R'_{(i,f)}=\varepsilon_i\otimes b_f$ for all $(i,f)\in S$.

Fix $f\in E(N)$. By \eqref{eq:coordinate-fibre-rank}, the vectors
$\varepsilon_i\otimes b_f$, $i\in I$, form a basis for the span of
the columns $R'_{(e,f)}$, $e\in E(M)$. Since $P$ is loopless, each
column has a unique nonzero coordinate vector $a_{e,f}\in\F^I$ in
this basis, giving
\[
 R'_{(e,f)}=a_{e,f}\otimes b_f.
\]
Fix $f_0\in E(N)$. For each $e\in E(M)$, we show that $a_{e,f}$ is
proportional to $a_{e,f_0}$ for all $f\in E(N)$.
Since $N$ is connected, every $f\ne f_0$ lies in a circuit containing
$f_0$. Let $C$ be any such circuit and put $C_0=C\setminus\{f_0\}$.
It therefore suffices to prove proportionality for all $f\in C_0$.
Both $B$ and the columns of $R'$ on
$\{e\}\times E(N)$ represent $N$ by \eqref{eq:coordinate-fibre-rank},
so the circuit relations are
$b_{f_0}=\sum_{f\in C_0}\alpha_f b_f$ and
$R'_{(e,f_0)}=\sum_{f\in C_0}\beta_f R'_{(e,f)}$, with all
coefficients nonzero. Substituting the first relation into
$a_{e,f_0}\otimes b_{f_0}$ and comparing with the second
relation gives, by independence of the $b_f$ for $f\in C_0$,
\begin{equation}\label{eq:descent-second-fibre}
 \alpha_f a_{e,f_0}=\beta_f a_{e,f}\qquad\text{for all }f\in C_0.
\end{equation}
Since all coefficients are nonzero, this proves the claim.

Put $a_e=a_{e,f_0}$ for each $e\in E(M)$ and set
$A=(a_e)_{e\in E(M)}$. Write $a_{e,f}=c_{e,f}a_e$, with $c_{e,f}\ne0$. Scaling
column $(e,f)$ of $R'$ by $c_{e,f}^{-1}$ gives $a_e\otimes b_f$,
the corresponding column of $A\otimes B$. To verify that $A$
represents $M$, use the fibre at $f_0$. Tensoring with $b_{f_0}\ne0$ is
injective and sends $a_e$ to $R'_{(e,f_0)}=a_e\otimes b_{f_0}$.
These columns represent $M$ by \eqref{eq:coordinate-fibre-rank}. The matrices $A,B$ have
$r(M),r(N)$ rows, respectively, and $R$ is projectively equivalent to
$A\otimes B$ by construction.

For $d\ge3$, we induct on $d$ to prove the same assertion for any
given $R$. Set $Q=P_{\{2,\ldots,d\}}$. By
\cref{lem:abstract-grouping}, $P$ has a tensor factorization into
$M_1,Q$. By \cref{lem:simple}, $Q$ is connected and simple.
Fixing the first coordinate in
\eqref{eq:tensor-factorization} gives a factorization of $Q$ into
$M_2,\ldots,M_d$. The case of two factors gives a matrix
$A_1\otimes R_Q$ projectively equivalent to $R$, where $A_1$ and
$R_Q$ represent $M_1$ and $Q$, respectively.
By induction, $A_2\otimes\cdots\otimes A_d=WR_Q\Delta$, where $W$
is invertible and $\Delta$ is invertible and diagonal. In
$A_1\otimes R_Q$, the same change is given by left multiplication
by $\mathrm{Id}\otimes W$ and right multiplication by
$\mathrm{Id}\otimes\Delta$, with identities on the rows and columns
of $A_1$, respectively. Hence $R$ is projectively
equivalent to $A_1\otimes\cdots\otimes A_d$, and this Kronecker product
represents $P$ in the given factorization.
\end{proof}

The represented tensor product of two nonempty simple binary matroids
over a common field is graphic if and only if one factor has no
circuits and the other is graphic~\cite[Main Theorem~(iii)]{FuMaWang}.
Together with \cref{thm:representation-intro}, this criterion gives
the following corollary.

\begin{corollary}\label[corollary]{thm:main}
Every nontrivial connected simple graphic matroid is tensor-prime.
\end{corollary}

\begin{proof}
Let $P$ be a nontrivial connected simple graphic matroid, and
suppose that it has a tensor factorization into two nontrivial
factors $M_1,M_2$. Since $P$ is $\F_2$-representable,
\cref{thm:representation-intro} realizes this factorization as a
represented tensor product over $\F_2$, with both factors
connected, simple, and binary. Each factor has more than one
element and is connected, so each contains a circuit. But~\cite{FuMaWang} requires one factor to have no circuits when
the represented product is graphic, a contradiction.
\end{proof}

For a matroid $Q$, write $\Aut(Q)$ for its automorphism group.
We apply \cref{cor:prime-regrouping,thm:representation-intro} to
determine the automorphism group of a represented tensor product
whose tensor-prime factors have projectively unique representations over the same field.

\begin{corollary}\label[corollary]{cor:regular-aut}
Let $P$ be a connected simple $\F$-representable matroid
with a tensor-prime factorization into $M_1,\ldots,M_d$.
If each $M_i$ is uniquely representable over $\F$ up to projective
equivalence, then
\[
 \Aut(P)\cong
 \left(\prod_{i=1}^{d}\Aut(M_i)\right)
 \rtimes
 \{\pi\in S_d : M_{\pi(i)}\cong M_i\text{ for all }1\le i\le d\},
\]
where, after identifying isomorphic matroids, the permutation group
acts by permuting the factors of $\prod_{i=1}^d\Aut(M_i)$.
\end{corollary}

\begin{proof}
Write $E(P)=\prod_{i=1}^d E(M_i)$ using the given factorization.
For $\varphi\in\Aut(P)$, labelling each $x\in E(P)$ by the tuple
of $\varphi(x)$ gives another tensor factorization with $d$
factors. By \cref{cor:prime-regrouping}, its factors come from a
partition of $\{1,\ldots,d\}$ into $d$ parts, so each part is a singleton.
Thus $\varphi$ permutes the coordinates and acts by a bijection
in each coordinate. By \eqref{eq:coordinate-fibre-rank}, the
restriction of $P$ to a fibre in coordinate $i$ is isomorphic to
$M_i$. Restricting $\varphi$ to the fibres shows that the coordinate
bijections are matroid isomorphisms. Put
$H=\{\pi\in S_d:M_{\pi(i)}\cong M_i\text{ for all }1\le i\le d\}$.
Define $p:\Aut(P)\to H$ by setting $p(\varphi)(i)=j$ when $\varphi$
sends the fibres in direction $i$ to fibres in direction $j$.
Composition of automorphisms gives
$p(\psi\circ\varphi)=p(\psi)\circ p(\varphi)$, so $p$ is a homomorphism.

By \cref{thm:representation-intro}, choose $\F$-representations
$A_i$ of $M_i$ so that $A_1\otimes\cdots\otimes A_d$ represents $P$.
By hypothesis, any other such representation $A'_i$ has the
form $A'_i=W_iA_i\Delta_i$, with $W_i$ invertible and $\Delta_i$ invertible
diagonal. Tensoring gives
\[
 \bigotimes_{i=1}^d A'_i
 =
 \left(\bigotimes_{i=1}^d W_i\right)
 \left(\bigotimes_{i=1}^d A_i\right)
 \left(\bigotimes_{i=1}^d \Delta_i\right).
\]
The two Kronecker products are projectively equivalent, so both
represent $P$. An automorphism of $M_i$ permutes the columns of
$A_i$ to give another representation of $M_i$, so the automorphism
acting in coordinate $i$ preserves $P$. The elements of $\ker p$ are
therefore exactly the maps
$(x_1,\ldots,x_d)\mapsto(\alpha_1(x_1),\ldots,\alpha_d(x_d))$
with $\alpha_i\in\Aut(M_i)$ for all $1\le i\le d$. These maps compose
coordinatewise, giving $\ker p\cong\prod_{i=1}^d\Aut(M_i)$.
For each isomorphism class of
factors, choose a representative and fix an isomorphism from each factor
in that class to the representative. With these common labels, the
preceding tensor identity allows us to use the same representation matrix
for all factors in each class. For each $\pi\in H$ and each
$x=(x_1,\ldots,x_d)\in E(P)$, define $s(\pi)(x)$ by
$(s(\pi)(x))_{\pi(i)}=x_i$ for all $1\le i\le d$. The resulting column
permutation is induced by a permutation of the rows of the Kronecker
product, so $s(\pi)$ is an automorphism of $P$. Since
$s(\pi\sigma)=s(\pi)s(\sigma)$ and $p(s(\pi))=\pi$, the map $s$ is a
section of $p$. Thus every $\varphi\in\Aut(P)$ has a unique expression
$\alpha s(\pi)$, where $\pi=p(\varphi)$ and
$\alpha=\varphi s(\pi)^{-1}\in\ker p$.
Conjugation by $s(\pi)$ sends the $i$th factor of the
kernel to the $\pi(i)$th factor. This gives the stated semidirect product.
\end{proof}

In particular, the formula holds for representable products with
binary prime factors and for products representable over $\F_3$,
by \cite[Proposition~6.6.5 and Corollary~14.6.1]{Oxley}.

\section*{Statement on the use of AI}
\noindent The authors developed the original results and main methods. ChatGPT and OpenAI's Codex assisted with proofs, computational checks, literature searches, and language editing. 
The authors verified the arguments and results and take full responsibility for the manuscript.

\Needspace{9\baselineskip}
\medskip
\begingroup
\small
\noindent $^{1,3,4}$\,School of Mathematics, Hunan University,
Changsha 410082, Hunan, P. R. China\par
\noindent\textit{Email address:} zihaoh@hnu.edu.cn\par
\noindent\textit{Email address:} miaowangmath@hnu.edu.cn\par
\noindent\textit{Email address:} wangsuijie@hnu.edu.cn\par

\medskip
\noindent $^{2}$\,College of Science, National University of Defense
Technology, Changsha 410073, Hunan, P. R. China\par
\noindent\textit{Email address:} liangweikang08@163.com\par
\endgroup

\begin{thebibliography}{99}
\small
\interlinepenalty=10000
\setlength{\itemsep}{2pt}
\newcommand*{\bibtitlelink}[2]{\href{#1}{\emph{#2}}}

\bibitem{Anderson}
N.~Anderson,
\bibtitlelink{https://doi.org/10.1007/s40687-024-00452-z}{Matroid products in tropical geometry},
Res. Math. Sci. \textbf{11} (2024), Article~38.

\bibitem{BercziEtAlFull}
K.~B\'erczi, B.~Geh\'er, A.~Imolay, L.~Lov\'asz, C.~Padr\'o, and T.~Schwarcz,
\bibtitlelink{https://doi.org/10.1137/1.9781611978971.15}{Interaction between
skew-representability, tensor products, extension properties, and rank inequalities},
in \emph{Proceedings of the 2026 Annual ACM-SIAM Symposium on Discrete Algorithms
(SODA)} (K.~G.~Larsen and B.~Saha, eds.),
SIAM, Philadelphia, PA, 2026, pp.~328--354.
Extended version, \href{https://arxiv.org/abs/2507.10709v2}{arXiv:2507.10709v2}.

\bibitem{BrakensiekTensorRigidity}
J.~Brakensiek, M.~Dhar, J.~Gao, S.~Gopi, and M.~Larson,
\bibtitlelink{https://doi.org/10.1007/s00493-026-00208-z}{Rigidity matroids and
linear algebraic matroids with applications to matrix completion and
tensor codes},
Combinatorica \textbf{46} (2026), Article~15.

\bibitem{CrapoSchmitt}
H.~Crapo and W.~Schmitt,
\bibtitlelink{https://doi.org/10.1016/j.jcta.2005.02.004}{A unique factorization theorem for matroids},
J. Combin. Theory Ser.~A \textbf{112} (2005), 222--249.

\bibitem{CruickshankEtAl}
J.~Cruickshank, B.~Jackson, T.~Jord\'an, and S.-I.~Tanigawa,
\bibtitlelink{https://doi.org/10.1017/9781009766012.007}{Rigidity of graphs
and frameworks: a matroid theoretic approach},
in \emph{Surveys in Combinatorics 2026}
(A.~Gagarin, R.~Behrend, M.~Lettington, and I.~Aliev, eds.),
London Math. Soc. Lecture Note Ser., vol.~505,
Cambridge University Press, Cambridge, 2026, pp.~189--230.

\bibitem{FuMaWang}
H.~Fu, Y.~Ma, and S.~Wang,
\emph{Represented tensor products of binary matroids},
\href{https://arxiv.org/abs/2609.29227v1}{arXiv:2609.29227v1} (2026).

\bibitem{HammackImrichKlavzar}
R.~Hammack, W.~Imrich, and S.~Klav\v{z}ar,
\bibtitlelink{https://doi.org/10.1201/b10959}{Handbook of Product Graphs},
2nd ed., Discrete Mathematics and Its Applications,
CRC Press, Boca Raton, FL, 2011.

\bibitem{LasVergnas}
M.~Las Vergnas,
\bibtitlelink{https://doi.org/10.1016/0012-365X(81)90172-2}{On products of matroids},
Discrete Math. \textbf{36} (1981), 49--55.

\bibitem{Lim}
M.-H.~Lim,
\bibtitlelink{https://doi.org/10.1016/0095-8956(77)90026-0}{A product of matroids and its automorphism group},
J. Combin. Theory Ser.~B \textbf{23} (1977), 151--163.

\bibitem{LovaszFlats}
L.~Lov\'asz,
\bibtitlelink{https://www.researchgate.net/publication/246201488_Flats_in_matroids_and_geometric_graphs}{Flats in matroids and geometric graphs},
in \emph{Combinatorial Surveys: Proceedings of the Sixth British
Combinatorial Conference} (P.~J.~Cameron, ed.),
Academic Press, London, 1977, pp.~45--86.

\bibitem{MasonGlueing}
J.~H.~Mason,
\bibtitlelink{https://old.renyi.hu/bolyai_archivum/25-2.PDF\#page=76}{Glueing matroids together: a study of Dilworth truncations and
matroid analogues of exterior and symmetric powers},
in \emph{Algebraic Methods in Graph Theory}, vol.~II
(L.~Lov\'asz and V.~T.~S\'os, eds.),
Colloq. Math. Soc. J\'anos Bolyai, vol.~25,
North-Holland, Amsterdam, 1981, pp.~519--561.

\bibitem{Oxley}
J.~Oxley,
\bibtitlelink{https://doi.org/10.1093/acprof:oso/9780198566946.001.0001}{Matroid Theory},
2nd ed., Oxford Grad. Texts Math., vol.~21,
Oxford University Press, Oxford, 2011.

\bibitem{RinconTensorProblem}
F.~Rinc\'on,
\bibtitlelink{https://ems.press/content/serial-article-files/48169\#page=62}{Tensor products of matroids},
Problem~8 in \emph{Open Problems in Geometric, Algebraic and Topological
Combinatorics} (collected by E.~Swartz),
Oberwolfach Rep. \textbf{20} (2023), 3310--3311.

\bibitem{Sabidussi}
G.~Sabidussi,
\bibtitlelink{https://doi.org/10.1007/BF01162967}{Graph multiplication},
Math. Z. \textbf{72} (1959), 446--457.

\bibitem{Tyomkyn}
M.~Tyomkyn,
\emph{Linear matroid products: a synthetic approach},
\href{https://arxiv.org/abs/2609.16747v2}{arXiv:2609.16747v2} (2026).

\bibitem{TyomkynNonmaximal}
M.~Tyomkyn,
\emph{Generic tensor products are not maximal},
\href{https://arxiv.org/abs/2610.37616v1}{arXiv:2610.37616v1} (2026).
\end{thebibliography}
\end{document}